\documentclass[11pt]{amsart}

\author[B.~Ba\v{s}i\'{c}]{Bojan Ba\v{s}i\'{c}}
\address{\parbox{\linewidth}{
Department of Mathematics and Informatics, University of Novi Sad\\
Trg Dositeja Obradovi\'{c}a 4, 21000 Novi Sad, Serbia\\
ORCID: \url{https://orcid.org/0000-0002-1607-7139}\\[-8pt]}}
\email{bojan.basic@dmi.uns.ac.rs}

\author[C.~Sanna]{Carlo Sanna}
\address{\parbox{\linewidth}{
Department of Mathematical Sciences, Politecnico di Torino\\
Corso Duca degli Abruzzi 24, 10129 Torino, Italy\\
ORCID: \url{https://orcid.org/0000-0002-2111-7596}\\[-8pt]}}
\email{carlo.sanna@polito.it}

\keywords{Congruences, Dickson's conjecture, discriminator, integer sequences, perfect powers, prime numbers}

\subjclass[2020]{Primary: 11A07, 11A41 Secondary: 11A99}

\title{Some discriminator sequences}

\usepackage{amsmath}
\usepackage{amssymb}
\usepackage{amsthm}
\usepackage{bm}
\usepackage[left=1.15in, right=1.15in, top=.72in, bottom=.72in]{geometry}
\usepackage[colorlinks=true]{hyperref}
\usepackage{comment}
\usepackage{enumitem}
\setlist[enumerate]{label=(\roman*),labelindent=1em,itemsep=0.5em,topsep=0.5em}

\newtheorem{theorem}{Theorem}[section]
\newtheorem{corollary}[theorem]{Corollary}
\newtheorem{lemma}[theorem]{Lemma}
\newtheorem{claim}[theorem]{Claim}
\newtheorem{proposition}[theorem]{Proposition}
\theoremstyle{remark}

\theoremstyle{plain}
\newtheorem{conjecture}[theorem]{Conjecture}

\DeclareMathOperator{\lcm}{lcm}

\begin{document}

\begin{abstract}
Let $\bm{a} = (a_n)_{n \geq 0}$ be a sequence of pairwise distinct integers.
The \emph{discriminator} of $\bm{a}$ is the sequence $\bm{d} = (d_n)_{n \geq 0}$ such that $d_n$ is the minimal positive integer $m$ for which $a_0, \dots, a_n$ are pairwise distinct modulo $m$.
This notion was introduced by Arnold, Benkoski, and McCabe in 1985; and since then the discriminators of several sequences have been studied.
A sequence that is the discriminator of some sequence is a \emph{discriminator sequence}.

In this paper, we prove several results concerning discriminator sequences.
In particular, we show that some sequences of noncomposite numbers and the sequence of $k$th powers, for a positive integer $k$, are discriminator sequences.
\end{abstract}

\maketitle

\section{Introduction}

Let $\bm{a} = (a_n)_{n \geq 0}$ be a sequence of pairwise distinct integers.
The \emph{discriminator} of $\bm{a}$ is the sequence $\bm{d} = (d_n)_{n \geq 0}$ such that $d_n$ is the minimal positive integer $m$ for which $a_0, \dots, a_n$ are pairwise distinct modulo $m$.
The notion of discriminator was introduced in 1985 by Arnold, Benkoski, and McCabe~\cite{MR786528}, who (motivated by the study of a fast algorithm to compute the square root of a perfect square) provided a simple description of the discriminator of the sequence of perfect squares $(n^2)_{n \geq 0}$.
Since then, researchers have studied the discriminators of several sequences, including: perfect powers~\cite{MR1054561,MR1341262,MR960020,MR1069073}, polynomials~\cite{MR1398080,MR1399700,MR3045216,MR3425201,MR4821905,MR1654890}, linearly recurrent sequences~\cite{MR3911701,MR4197843,MR3925137,MR4346287,FFM3,MR3920661,MR3425227}, and $k$-regular sequences~\cite{MR3573428}.

A sequence that is the discriminator of some sequence is a \emph{discriminator sequence}.
Haque~\cite[Section~2.3]{HaqueThesis} considered the problem of determining whether a given sequence is a discriminator sequence or not, and provided some conditions.
For instance, as a corollary of one of his results~\cite[p.~25]{HaqueThesis}, he deduced that $(p^{n})_{n \geq 0}$ is a discriminator sequence for every prime number~$p$.
The following proposition is easy to prove and summarizes some simple necessary conditions for a sequence to be a discriminator sequence.

\begin{proposition}\label{pro:basic-necessary}
    If $\bm{d} = (d_n)_{n \geq 0}$ is a discriminator sequence then:
    \begin{enumerate}[label=(N\arabic*)]
        \item\label{pro:basic-necessary:ite:1} $d_0 = 1$;
        \item\label{pro:basic-necessary:ite:2} $d_n \geq n + 1$ for every integer $n \geq 0$;
        \item\label{pro:basic-necessary:ite:3} $d_{n + 1} \geq d_n$ for every integer $n \geq 0$.
    \end{enumerate}
\end{proposition}

Note that conditions \ref{pro:basic-necessary:ite:1}--\ref{pro:basic-necessary:ite:3} are necessary but not sufficient.
For instance, every sequence of positive integers starting with $1, 4, 6$ cannot be a discriminator sequence.
Indeed, if it were the discriminator of $\bm{a}$ then $a_0 \equiv a_1$ modulo $2$ and $3$, but $a_0 \not\equiv a_1 \pmod {6}$, which is impossible.

The purpose of this paper is to provide some families of discriminator sequences and some related results.
The first result concerns sequences of prime numbers.

\begin{theorem}\label{thm:thin-primes}
    Let $\bm{d} = (d_n)_{n \geq 0}$ be a sequence satisfying \ref{pro:basic-necessary:ite:1}--\ref{pro:basic-necessary:ite:3} and suppose that:
    \begin{samepage}
    \begin{enumerate}[label=(A\arabic*)]
        \item\label{thm:thin-primes:ite:1} $\sum_{d \in \mathcal{D}} 1/d < +\infty$, where $\mathcal{D} := \{d_n : n \geq 0\}$;
        \item\label{thm:thin-primes:ite:2} $d_n$ is prime for every integer $n \geq 1$.
    \end{enumerate}
    \end{samepage}
    Then $\bm{d}$ is a discriminator sequence.
\end{theorem}

It is natural to wonder how much condition~\ref{thm:thin-primes:ite:1} of Theorem~\ref{thm:thin-primes} might be relaxed.
The next result gives an answer conditional on the Dickson conjecture (Conjecture~\ref{con:dickson} below).

\begin{samepage}
\begin{theorem}\label{thm:dickson-primes}
    Let $\bm{d} = (d_n)_{n \geq 0}$ be a sequence satisfying \ref{pro:basic-necessary:ite:1}--\ref{pro:basic-necessary:ite:3}, \ref{thm:thin-primes:ite:2}, and suppose that
    \begin{enumerate}[label=(B\arabic*)]
        \item\label{thm:dickson-primes:ite:1} there exist relatively prime integers $c$ and $M > 0$ such that $d_m$ does not divide $M$ for every integer $m \geq 1$ and $d_n \equiv c \pmod M$ only for finitely many integers $n \geq 0$.
    \end{enumerate}
    If the Dickson conjecture is true, then $\bm{d}$ is a discriminator sequence.
\end{theorem}
\end{samepage}

As a matter of example, Theorem~\ref{thm:dickson-primes} readily implies the following corollary.

\begin{corollary}
    Let $c$ and $M \geq 3$ be relatively prime integers, put $d_0 := 1$ and, for every integer $n \geq 1$, let $d_n$ be the $n$th prime number that does not divide $M$ and is not equal to $c$ modulo $M$  (which exists by Dirichlet's theorem on primes in arithmetic progression).
    If the Dickson conjecture is true, then $(d_n)_{n \geq 0}$ is a discriminator sequence.
\end{corollary}

Note that the sequence of positive integers $(n + 1)_{n \geq 0}$ is the discriminator of the sequence of nonnegative integers $(n)_{n \geq 0}$.
The following result concerns the sequence of $k$th powers.

\begin{theorem}\label{thm:powers}
    Let $k \geq 1$ be an integer.
    Then the sequence $\big((n + 1)^k\big)_{n \geq 0}$ is a discriminator sequence.
\end{theorem}

As already mentioned, no sequence of positive integers starting with $1, 4, 6$ can be a discriminator sequence.
It is natural to wonder if a sequence of integers $\bm{d}$ such that every initial segment of $\bm{d}$ coincides with the initial segment of a discriminator sequence must itself be a discriminator sequence.
The next result shows that this is not the case.

Let $(p_n)_{n \geq 1}$ be the strictly increasing sequence of prime numbers, and let $\bm{\pi} = (\pi_n)_{n \geq 0}$ be the sequence of \emph{primorials}, which is defined by $\pi_0 := 1$ and $\pi_n := p_1 \cdots p_n$ for every integer~$n \geq 1$.

\begin{theorem}\label{thm:primorials}
    The following properties hold.
    \begin{enumerate}[label=(P\arabic*)]
        \item\label{thm:primorials:ite:1} For every integer $N \geq 1$, there exists a discriminator sequence starting with $\pi_0, \dots, \pi_N$; but
        \item\label{thm:primorials:ite:2} the sequence of primorials $\bm{\pi}$ is not a discriminator sequence.
    \end{enumerate}
\end{theorem}

The rest of the paper is structured as follows.
Section~\ref{sec:preliminaries} provides some preliminary lemmas, while Sections~\ref{sec:thin-primes}--\ref{sec:primorials} give the proofs of the theorems.

\section*{Acknowledgments}

The present collaboration was sparked during the Italian Discrete Mathematics Workshop, held 16th--17th of September 2026 in Turin, Italy, and the authors are grateful to the workshop organizers for their hospitality: Marién Abreu, Hilal Hama Karim, Riccardo Walter Maffucci, Davide Mattiolo, Giuseppe Mazzuoccolo, and Silvia Pagani.

B.~Ba\v{s}i\'{c} was supported by the Ministry of Science, Technological Development and Innovation of the Republic of Serbia (grants no. 451-03-33/2026-03/200125 and 451-03-34/2026-03/200125).
C.~Sanna is a member of GNSAGA of INdAM and of CrypTO, the group of Cryptography and Number~Theory of Politecnico di Torino

\section{Preliminaries}\label{sec:preliminaries}

Hereafter, the letter $p$ is reserved for prime numbers and $\nu_p$ denotes the $p$-adic valuation.
For all integers $k, d \geq 1$ and integer vectors $\bm{\alpha} = (\alpha_1, \dots, \alpha_k) \in (\mathbb{Z}^+)^k$ and $\bm{\beta} = (\beta_1, \dots, \beta_k) \in \mathbb{Z}^k$, let $\varrho_{\bm{\alpha},\bm{\beta}}(d)$ denote the number of $x \in \{1, \dots, d\}$ for which there exists $i \in \{1, \dots, k\}$ such that $\alpha_i x + \beta_i \equiv 0 \pmod d$.
Recall the following conjecture by Dickson~\cite{zbMATH02653140}.

\begin{conjecture}[Dickson's conjecture]\label{con:dickson}
    Let $k \geq 1$ be an integer, $\bm{\alpha} = (\alpha_1, \dots, \alpha_k) \in (\mathbb{Z}^+)^k$, and $\bm{\beta} = (\beta_1, \dots, \beta_k) \in \mathbb{Z}^k$.
    There exist infinitely many positive integers $n$ such that
    \begin{equation*}
        \alpha_1 n + \beta_1, \dots, \alpha_k n + \beta_k
    \end{equation*}
    are primes if and only if $\varrho_{\bm{\alpha},\bm{\beta}}(p) < p$ for every prime number $p$.
\end{conjecture}

The following lemma is an application of a simple sieve; more or less similar results appear in the literature (cf.~\cite[Theorem~7.4]{MR1732941}).

\begin{lemma}\label{lem:thin-sieve}
    Let $k$ be a positive integer, $\bm{\alpha} = (\alpha_1, \dots, \alpha_k) \in (\mathbb{Z}^+)^k$, $\bm{\beta} = (\beta_1, \dots, \beta_k) \in \mathbb{Z}^k$, and $\mathcal{D}$ be a set of pairwise relatively prime positive integers.
    Furthermore, let $\mathcal{S}$ be the set of positive integers $n$ such that $\alpha_i n + \beta_i \not\equiv 0 \pmod d$ for every $i \in \{1, \dots, k\}$ and $d \in \mathcal{D}$.
    
    Suppose that
    \begin{equation}\label{equ:thin-sieve:1}
        \sum_{d \,\in\, \mathcal{D}} \frac1{d} < +\infty
    \end{equation}
    and that $\varrho_{\bm{\alpha},\bm{\beta}}(d) < d$ for every $d \in \mathcal{D}$.
    Then $\mathcal{S}$ has a positive natural density.
\end{lemma}
\begin{proof}
    For each $d \in \mathcal{D}$, let $\mathcal{T}_d$ be the set of positive integers $n$ such that $\alpha_i n + \beta_i \equiv 0 \pmod d$ for some $i \in \{1, \dots, k\}$.
    It is clear that $\mathcal{T}_d$ has natural density equal to $\varrho_{\bm{\alpha},\bm{\beta}}(d) / d$.
    Let $y > 1$ be a real number and $\mathcal{S}_y$ be the set of positive integers $n$ such that $\alpha_i n + \beta_i \not\equiv 0 \pmod d$ for every $i \in \{1, \dots, k\}$ and $d \in \mathcal{D} \cap [1, y]$.
    Since the elements of $\mathcal{D}$ are pairwise relatively prime, the Chinese remainder theorem implies that $\mathcal{S}_y$ has natural density equal to
    \begin{equation}\label{equ:thin-sieve:2}
        \delta_y := \prod_{\substack{d \,\in\, \mathcal{D} \\ d \,\leq\, y}} \left(1 - \frac{\varrho_{\bm{\alpha},\bm{\beta}}(d)}{d}\right) .
    \end{equation}
    For every $d \in \mathcal{D}$ and $i \in \{1, \dots, k\}$, the equation $\alpha_i x + \beta_i \equiv 0 \pmod d$ has at most $\gcd(\alpha_i, d)$ solutions modulo $d$, and consequently
    \begin{equation}\label{equ:thin-sieve:3}
        \varrho_{\bm{\alpha},\bm{\beta}}(d)
        \leq \sum_{i \,=\, 1}^k \gcd(\alpha_i, d)
        \leq \sum_{i \,=\, 1}^k \alpha_i .
    \end{equation}
    Thus \eqref{equ:thin-sieve:1} and \eqref{equ:thin-sieve:3} imply that
    \begin{equation}\label{equ:thin-sieve:4}
        \sum_{d \,\in\, \mathcal{D}} \frac{\varrho_{\bm{\alpha},\bm{\beta}}(d)}{d} < +\infty .
    \end{equation}
    From \eqref{equ:thin-sieve:4} and the hypothesis that $\varrho_{\bm{\alpha},\bm{\beta}}(d) < d$ for every $d \in \mathcal{D}$, it follows that the limit
    \begin{equation}\label{equ:thin-sieve:5}
        \delta := \lim_{y \,\to\, +\infty} \delta_y
        = \prod_{d \,\in\, \mathcal{D}} \left(1 - \frac{\varrho_{\bm{\alpha},\bm{\beta}}(d)}{d}\right)
    \end{equation}
    exists and is a positive real number.
    
    Now it suffices to prove that the natural density of $\mathcal{S}$ is equal to $\delta$.
    Hereafter, ignore the finitely many positive integers $n$ such that $\alpha_i n + \beta_i = 0$ for some $i \in \{1, \dots, k\}$, since they have no effect on the natural density of $\mathcal{S}$.
    Let $x \geq 1$ be a real number and let $A$ be the maximum of $\alpha_1, \dots, \alpha_k$ and $|\beta_1|, \dots, |\beta_k|$.
    If $n \in (\mathcal{S}_y \setminus \mathcal{S}) \cap [1, x]$ then $n \in \mathcal{T}_d$ for some $d \in \mathcal{D} \cap {(y, 2Ax]}$.
    Note also that $\mathcal{S} \subseteq \mathcal{S}_y$.
    Hence
    \begin{align}\label{equ:thin-sieve:6}
        0 &\leq
        \big|\mathcal{S}_y \cap [1, x]\big| - \big|\mathcal{S} \cap [1, x]\big|
        \leq \sum_{d \,\in\, \mathcal{D} \,\cap\, {(y, 2Ax]}} \big|\mathcal{T}_d \cap [1, x]\big| \nonumber\\
        &\leq \sum_{d \,\in\, \mathcal{D} \,\cap\, {(y, 2Ax]}} \varrho_{\bm{\alpha},\bm{\beta}}(d) \! \left(\frac{x}{d} + 1\right)
        \leq (2A + 1) x \sum_{\substack{d \,\in\, \mathcal{D} \\ d \,>\, y}} \frac{\varrho_{\bm{\alpha},\bm{\beta}}(d)}{d} .
    \end{align}
    In turn, from \eqref{equ:thin-sieve:6} it follows that
    \begin{equation}\label{equ:thin-sieve:7}
        \limsup_{x \,\to\, +\infty} \left|\frac{\big|\mathcal{S}_y \cap [1, x]\big|}{x} - \frac{\big|\mathcal{S} \cap [1, x]\big|}{x}\right|
        = \limsup_{x \,\to\, +\infty} \left|\delta_y - \frac{\big|\mathcal{S} \cap [1, x]\big|}{x}\right|
        \leq (2A + 1) \sum_{\substack{d \,\in\, \mathcal{D} \\ d \,>\, y}} \frac{\varrho_{\bm{\alpha},\bm{\beta}}(d)}{d} .
    \end{equation}
    Finally, letting $y \to +\infty$ in \eqref{equ:thin-sieve:7} and employing \eqref{equ:thin-sieve:5} and \eqref{equ:thin-sieve:4} gives that the natural density of $\mathcal{S}$ is equal to $\delta$, as desired.
\end{proof}

The next result is a technical lemma that, essentially, states that it is possible to extend a certain $p$-adic isometry.

\begin{lemma}\label{lem:extension}
    Let $p$ be a prime number, let $\alpha_1, \dots, \alpha_n, \alpha$ be pairwise distinct integers, and let $\beta_1, \dots, \beta_n$ be integers.
    Suppose that
    \begin{equation}\label{lem:extension:equ:1}
        \nu_p(\alpha_i - \alpha_j) = \nu_p(\beta_i - \beta_j)
    \end{equation}
    for all integers $i$ and $j$ such that $1 \leq i < j \leq n$.
    Then there exist integers $r$ and $v \geq 0$ such that
    \begin{equation}\label{lem:extension:equ:2}
        \nu_p(\alpha - \alpha_j) = \nu_p(\beta - \beta_j)
    \end{equation}
    for all integers $\beta$ and $j$ such that $\beta \equiv r \pmod {p^{v+1}}$ and $1 \leq j \leq n$.
\end{lemma}
\begin{proof}
    Let $v$ be the maximum of $\nu_p(\alpha - \alpha_i)$ for $i \in \{1, \dots, n\}$.
    Note that $v$ is finite since $\alpha_1, \dots, \alpha_n, \alpha$ are pairwise distinct.
    Let $I$ be the set of integers $i$ such that $1 \leq i \leq n$ and $\nu_p(\alpha - \alpha_i) = v$.
    Fix some $k \in I$.
    This is possible since $I$ is nonempty.
    Let $\gamma_i := (\alpha_i - \alpha_k) / p^v$ and $\delta_i := (\beta_i - \beta_k) / p^v$ for every $i \in I$.
    If $i \in I$ then
    \begin{equation*}
        \gamma_i = \frac{\alpha - \alpha_k}{p^v} - \frac{\alpha - \alpha_i}{p^v} ,
    \end{equation*}
    so that $\gamma_i$ is an integer and, by \eqref{lem:extension:equ:1}, also $\delta_i$ is an integer.
    Moreover, for all $i, j \in I$, it follows from \eqref{lem:extension:equ:1} that $\gamma_i \equiv \gamma_j \pmod p$ if and only if $\delta_i \equiv \delta_j \pmod p$.
    Therefore, the number of distinct residues modulo $p$ among the integers $\gamma_i$ with $i \in I$ is equal to the number of distinct residues modulo $p$ among the integers $\delta_i$ with $i \in I$.
    Put $\gamma := (\alpha - \alpha_k) / p^v$, which is an integer since $k \in I$.
    From the maximality of $v$ it follows that $\gamma_i \not\equiv \gamma \pmod p$ for every $i \in I$.
    Therefore, there exists an integer $\delta$ such that $\delta_i \not\equiv \delta \pmod p$ for every $i \in I$.
    Define $r := \beta_k + p^v \delta$.

    Let $\beta$ and $j$ be integers such that $\beta \equiv r \pmod {p^{v+1}}$ and $1 \leq j \leq n$.
    The construction of $r$ implies that $\nu_p(\beta - \beta_i) = v$ for every $i \in I$.
    If $j \in I$ then $\nu_p(\alpha - \alpha_j) = v$ and \eqref{lem:extension:equ:2} follows.
    Hence, suppose that $j \notin I$.
    Then $j \neq k$ and $\nu_p(\alpha - \alpha_j) < v$.
    From $\nu_p(\alpha - \alpha_k) = v$ and \eqref{lem:extension:equ:1} it follows that
    \begin{equation}\label{lem:extension:equ:3}
        \nu_p(\alpha - \alpha_j) = \nu_p(\alpha_k - \alpha_j)
            = \nu_p(\beta_k - \beta_j) .
    \end{equation}
    Thus $\nu_p(\beta_k - \beta_j) < v$, which combined with $\nu_p(\beta - \beta_k) = v$ yields that
    \begin{equation}\label{lem:extension:equ:4}
        \nu_p(\beta_k - \beta_j) = \nu_p(\beta - \beta_j) .
    \end{equation}
    Putting together \eqref{lem:extension:equ:3} and \eqref{lem:extension:equ:4} gives \eqref{lem:extension:equ:2}.
\end{proof}

\section{Proof of Theorem~\ref{thm:thin-primes}}\label{sec:thin-primes}

Let $\bm{d} = (d_n)_{n \geq 0}$ be a sequence satisfying \ref{pro:basic-necessary:ite:1}--\ref{pro:basic-necessary:ite:3}, \ref{thm:thin-primes:ite:1}, and \ref{thm:thin-primes:ite:2}.
The goal is to construct a sequence $\bm{a} = (a_n)_{n \geq 0}$ such that $\bm{d}$ is the discriminator of $\bm{a}$.

The definition of $\bm{a}$ is recursive.
First, set $a_0 := 0$.
Then, for every integer $j \geq 1$, let $\ell_j$ be the least common multiple of $1, 2, \dots, d_j - 1$, let $x_j$ be a positive integer (whose existence will be proved later) such that
\begin{equation}\label{thm:thin-primes:equ:1}
    a_i \not\equiv \ell_j x_j \pmod {d_n}
\end{equation}
for all integers $i$ and $n$ such that $0 \leq i < j \leq n$; and define
\begin{equation}\label{thm:thin-primes:equ:2}
    a_j := \ell_j x_j .
\end{equation}
Let $n \geq 1$ be an integer.
On the one hand, if $m$ is an integer such that $1 \leq m < d_n$, then $m$ divides $\ell_n$.
Thus \eqref{thm:thin-primes:equ:2} and $a_0 = 0$ imply that $a_n \equiv a_0 \pmod m$.
Hence, the integers $a_0, \dots, a_n$ are not pairwise distinct modulo $m$.
On the other hand, from~\eqref{thm:thin-primes:equ:1} and~\eqref{thm:thin-primes:equ:2} it follows that $a_0, \dots, a_n$ are pairwise distinct modulo $d_n$.
Thus $\bm{d}$ is the discriminator of $\bm{a}$, as desired.

It only remains to prove the existence of $x_j$.
Let $j$ and $n$ be integers such that $n \geq j \geq 1$.
By~\ref{thm:thin-primes:ite:2} the integer $d_n$ is relatively prime to $\ell_j$.
Hence, for every integer $i$ such that $0 \leq i < j$, the congruence
\begin{equation*}
    a_i \equiv \ell_j x \pmod {d_n}
\end{equation*}
has exactly one solution modulo $d_n$.
This consideration together with \ref{pro:basic-necessary:ite:2} and~\ref{pro:basic-necessary:ite:3} implies that
\begin{equation*}
    \varrho_{\bm{\alpha}_j, \bm{\beta_j}}(d_n) \leq j < d_j \leq d_n ,
\end{equation*}
where
\begin{equation*}
    \bm{\alpha}_j := (\ell_j, \dots, \ell_j) \in (\mathbb{Z}^+)^j
    \quad \text{ and } \quad
    \bm{\beta}_j := (-a_0, \dots, -a_{j-1}) \in \mathbb{Z}^j .
\end{equation*}
Therefore, recalling~\ref{thm:thin-primes:ite:1}, the existence of $x_j$ follows from Lemma~\ref{lem:thin-sieve} applied with $k = j$ and $\mathcal{D} = \{d_n : n \geq j\}$.
The proof is complete.

\section{Proof of Theorem~\ref{thm:dickson-primes}}

Let $\bm{d} = (d_n)_{n \geq 0}$ be a sequence satisfying \ref{pro:basic-necessary:ite:1}--\ref{pro:basic-necessary:ite:3}, \ref{thm:thin-primes:ite:2}, and \ref{thm:dickson-primes:ite:1}.
The goal is to construct a sequence $\bm{a} = (a_n)_{n \geq 0}$ of pairwise distinct integers such that, for every  integer $i \geq 1$, every positive integer smaller than $d_i$ divides $a_i-a_{i-1}$, 
and for no integer $k \geq i$ does the modulus $d_k$ divide a difference of two of $a_0,\ldots,a_i$; so that $\bm{d}$ is the discriminator of $\bm{a}$.

The construction of $\bm{a}$ proceeds by induction on $i$.
Put $a_0 := 0$ and, for an integer $i \geq 1$, suppose that $a_0,\ldots,a_{i-1}$ have been constructed. 
Define
\begin{equation*}
    B_i := M \lcm(1,\ldots,d_i-1) \prod_{j \,=\, 0}^{i - 2}(a_{i-1}-a_j)
\end{equation*}
and $a_i := a_{i-1}+B_i p_i$, where $p_i$ is an appropriate prime number to be chosen later.
Put also
\begin{equation*}
    K_j := \frac{B_i}{a_{i-1}-a_j} \quad \text{ for } 0 \leq j < i - 1 .
\end{equation*}
Then
\begin{align*}
    a_i - a_{i-1} &= B_i p_i , \\
    a_i - a_j &= (a_{i-1} - a_j)(1 + K_j p_i) \quad \text{ for } 0 \leq j < i - 1 .
\end{align*}
From \ref{thm:thin-primes:ite:2}, the first part of \ref{thm:dickson-primes:ite:1}, and the induction hypothesis, it follows that $d_k$ does not divide $B_i$ for every integer $k \geq i$.
Hence, also thanks to the second part of \ref{thm:dickson-primes:ite:1}, it suffices to choose the prime number $p_i$ so that $p_i \equiv c \pmod M$ and all prime
factors of the numbers $1 + K_j p_i$ ($0 \leq j < i - 1$) are equal to $c$ modulo $M$ and larger than each of the finitely many integers $d_n$ such that $d_n \equiv c \pmod M$.

Since $c$ and $M$ are relatively prime, there exists an integer $t \geq 2$ such that $c^t \equiv 1 \pmod M$.
Pick sufficiently large pairwise distinct prime numbers $q_0, \dots, q_{i-2}$ such that $q_j \equiv c \pmod M$ (which is possible by Dirichlet's theorem on primes in arithmetic progressions) and $q_j$ does not divide $K_h (K_h - K_\ell)$, for all integers $j,h,\ell \in [0, i - 2]$ with $h \neq \ell$. Put
\begin{equation*}
    T := M \prod_{j=0}^{i-2} q_j^{t-1} .
\end{equation*}
By the Chinese remainder theorem, there exists a positive integer $u$ such that, for every integer $n$, if $n \equiv u \pmod T$, then $n \equiv c \pmod M$ and $1 + K_j n \equiv 0 \pmod {q_j^{t-1}}$ for every integer $j \in [0, i - 2]$.
Define the linear forms
\begin{equation*}
    f_1(x) := u + T x
    \quad\text{ and }\quad
    f_{2 + j}(x) := \frac{1 + K_j(u + Tx)}{q_j^{t-1}}
    \quad \text{ for } 0 \leq j < i - 1 .
\end{equation*}
Note that $f_1, \dots, f_{i} \in \mathbb{Z}[x]$.
By construction, for every integer $n \geq 1$, the values 
\begin{equation}\label{thm:dickson-primes:equ:1}
    f_1(n), \ldots, f_{i}(n)
\end{equation}
are integers equal to $c$ modulo $M$ (recall that $M$ divides $K_j$ and $q_j^{t-1}\equiv c^{-1}\pmod M$).
Moreover, there exists no prime number $p$ that divides the product of the values \eqref{thm:dickson-primes:equ:1} for every $n \in \{1, \dots, p\}$.
Indeed, if $p$ divides $M$, none of the forms has a root modulo $p$.
If $p = q_j$ for some $j$, then only $f_{2+j}$ has a root modulo $p$ (as its leading coefficient $K_j T/q_j^{t-1}$ is relatively prime to $p$), whereas the remaining forms have no roots modulo $p$ by the choice of the primes $q_j$.
Finally, if $p$ does not divide $T$, each form has at most one root modulo $p$, since no such prime divides both coefficients of any of the forms.
Furthermore, if $p \leq i$, only $f_1$ has a root modulo $p$, since $p$ divides every $K_j$, while if $p > i$, the roots of the $i$ forms cannot cover all residue classes modulo $p$.
Assume Dickson's conjecture.
Then there exist infinitely many positive integers $n$ such that the values \eqref{thm:dickson-primes:equ:1} are all prime.
Taking $p_i = f_1(n)$ for a sufficiently large such $n$ completes the proof.

\section{Proof of Theorem~\ref{thm:powers}}

Fix an integer $k \geq 1$.
Let $\bm{d} := (d_n)_{n \geq 0}$ be defined by $d_n := (n + 1)^k$ for every integer $n \geq 0$.
If $k = 1$ then it has been already observed that $\bm{d}$ is a discriminator sequence.
Hence, assume that $k \geq 2$.
The goal is to construct a sequence $\bm{a} = (a_n)_{n \geq 0}$ such that $\bm{d}$ is the discriminator of $\bm{a}$.
The sequence $\bm{a}$ is constructed by setting $a_0 := 0$ and, for every integer $n \geq 1$, letting
\begin{equation}\label{thm:powers:equ:1}
    a_n := n^k P_n^{k - 1} b_n ,
\end{equation}
where
\begin{equation}\label{thm:powers:equ:2}
    P_n := \prod_{p \,<\, d_n} p
\end{equation}
and $b_n$ is an appropriate positive integer to be defined later.

Suppose that the sequence $\bm{b} := (b_n)_{n \geq 1}$ is constructed so that for all integers $i \geq 1$, $j \in {[1, i)}$, and every prime number $p$ the following properties hold.
\begin{enumerate}[label=(X\arabic*)]
    \item\label{thm:powers:ite:1} $b_i$ is squarefree and relatively prime to $P_i$.
    \item\label{thm:powers:ite:2} The $p$-adic valuation of $a_i$ satisfies
    \begin{equation*}
        \nu_p(a_i) = \begin{cases}
            k \nu_p(i) + k - 1 & \text{ if } p < d_i ; \\
            \nu_p(b_i) \leq 1 & \text{ if } p \geq d_i .
        \end{cases}
    \end{equation*}
    \item\label{thm:powers:ite:3} If $\nu_p(a_i) = \nu_p(a_j)$ and $p < d_i$ then
    \begin{align*}
        \nu_p(i) &= \nu_p(j) , \\
        \nu_p(a_i) &= \nu_p(a_j) = k \nu_p(i) + k - 1 , \\
        \nu_p(a_i - a_j) &= \nu_p(a_i) + \nu_p(i - j) - \nu_p(i) .
    \end{align*}
    \item\label{thm:powers:ite:4} If $p \geq d_i$ then $\nu_p(a_i - a_j) \leq 1$.
    \item\label{thm:powers:ite:5} $a_i > a_{i - 1}$.
\end{enumerate}
(Note that for $i = 1$ there is no integer $j \in {[1, i)}$ and so \ref{thm:powers:ite:3} and \ref{thm:powers:ite:4} are vacuously true.)
For every integer $m \geq 1$, let $s_k(m) := \prod_p p^{\lfloor \nu_p(m) / k\rfloor}$.
It follows easily that $d_n$ divides $m$ if and only if $n + 1$ divides $s_k(m)$, for all integers $n \geq 0$.

\begin{claim}\label{thm:powers:claim:1}
    Let $i > j \geq 0$ be integers.
    Then $s_k(a_i - a_j)$ divides $i - j$.
\end{claim}
\begin{proof}
    Let $p$ be an arbitrary prime number.
    It suffices to prove that
    \begin{equation}\label{thm:powers:claim:1:equ:1}
        \left\lfloor \frac{\nu_p(a_i - a_j)}{k} \right\rfloor \leq \nu_p(i - j) .
    \end{equation}
    If $j = 0$ then \eqref{thm:powers:claim:1:equ:1} follows from \ref{thm:powers:ite:2} and the fact that $a_0 = 0$.
    Hence, assume that $j \geq 1$.
    If $p \geq d_i$ then \eqref{thm:powers:claim:1:equ:1} readily follows from \ref{thm:powers:ite:4}.
    Hence, assume that $p < d_i$.
    If $\nu_p(a_i) = \nu_p(a_j)$ then \ref{thm:powers:ite:3} implies that $\nu_p(i) = \nu_p(j)$ and
    \begin{align*}
        \nu_p(a_i - a_j) &= \nu_p(a_i) + \nu_p(i - j) - \nu_p(i) \\
            &= (k - 1) \nu_p(i) + \nu_p(i - j) + k - 1 \\
            &\leq k \nu_p(i - j) + k - 1 ,
    \end{align*}
    which implies \eqref{thm:powers:claim:1:equ:1}.
    Finally, suppose that $\nu_p(a_i) \neq \nu_p(a_j)$.
    Then
    \begin{equation}\label{thm:powers:claim:1:equ:2}
        \nu_p(a_i - a_j) = \min\!\big\{\nu_p(a_i), \nu_p(a_j) \big\} .
    \end{equation}
    If $p \geq d_j$ then \ref{thm:powers:ite:2} implies that $\nu_p(a_j) \leq 1$, which combined with \eqref{thm:powers:claim:1:equ:2} yields \eqref{thm:powers:claim:1:equ:1}.
    Hence, assume that $p < d_j$.
    From $\nu_p(a_i) \neq \nu_p(a_j)$, $p < d_i$, $p < d_j$, \ref{thm:powers:ite:2}, and \eqref{thm:powers:claim:1:equ:2} it follows that $\nu_p(i) \neq \nu_p(j)$ and
    \begin{equation}
        \nu_p(a_i - a_j) = k \min\!\big\{\nu_p(i), \nu_p(j)\} + k - 1
            = k \nu_p(i - j) + k - 1 ,
    \end{equation}
    which implies \eqref{thm:powers:claim:1:equ:1}.
\end{proof}

\begin{claim}
    The discriminator of $\bm{a}$ is equal to $\bm{d}$.
\end{claim}
\begin{proof}
    Let $n \geq 1$ be an integer.
    If $i$ and $j$ are integers such that $0 \leq j < i \leq n$ then Claim~\ref{thm:powers:claim:1} implies that
    \begin{equation*}
        s_k(a_i - a_j) \leq i - j \leq n ,
    \end{equation*}
    so that $n + 1$ does not divide $s_k(a_i - a_j)$, which in turn implies that $d_n$ does not divide $a_i - a_j$.
    Thus $a_0, \dots, a_n$ are pairwise distinct modulo $d_n$.

    Moreover, let $m$ be an integer such that $1 \leq m < d_n$.
    Write $m = m_0^k m_1$, where $m_0, m_1 \geq 1$ are integers and $m_1$ is $k$-free.
    Since $m < d_n$, it follows that $m_0 \leq n$.
    Put $i := m_0 \lfloor n / m_0 \rfloor$.
    Then $1 \leq i \leq n$ and $i > m_0(n/m_0 - 1)$, which implies $n+1 \leq i+m_0 \leq m_0(i+1)$ and so $m_1 = m/m_0^k < (i+1)^k = d_i$.
    Since $m_1$ is $k$-free, it follows that $m_1$ divides $P_i^{k-1}$.
    Hence, recalling that $m_0$ divides $i$, $a_0 = 0$, and \eqref{thm:powers:equ:1}, the integer $m$ divides $a_i - a_0$.
    Thus $a_0, \dots, a_n$ are not pairwise distinct modulo $m$.
    This proves that $\bm{d}$ is the discriminator of $\bm{a}$.
\end{proof}

It remains to construct $\bm{b}$ so that \ref{thm:powers:ite:1}--\ref{thm:powers:ite:5} hold.
This is done by induction on $n$.
Put $b_1 := 1$.
Let $n \geq 2$ be an integer and suppose that $b_1, \dots, b_{n - 1}$ have been constructed so that \ref{thm:powers:ite:1}--\ref{thm:powers:ite:5} hold for $i < n$.
The objective is to construct $b_n$ such that \ref{thm:powers:ite:1}--\ref{thm:powers:ite:5} hold for $i = n$.
This is done by determining some congruence conditions on $b_n$ and then applying a sieving argument.

Clearly, condition \ref{thm:powers:ite:1} is equivalent to
\begin{equation}\label{thm:powers:equ:2bis}
    b_n \not\equiv 0 \pmod p
\end{equation}
for every prime number $p < d_n$ and
\begin{equation}\label{thm:powers:equ:2tris}
    b_n \not\equiv 0 \pmod {p^2}
\end{equation}
for every prime number $p \geq d_n$.
Furthermore, condition \ref{thm:powers:ite:2} follows from \ref{thm:powers:ite:1}, \eqref{thm:powers:equ:1}, and \eqref{thm:powers:equ:2}.

Consider now condition \ref{thm:powers:ite:3}, which is the most involved.
Fix a prime number $p$ such that $p < d_n$.
Put $w := \nu_p(n)$ and $z := k w + k - 1$.
Let $I$ be the set of integers $i$ such that $1 \leq i < n$ and $\nu_p(a_i) = z$.
For every $i \in I$, define $\alpha_i := i / p^w$ and $\beta_i := a_i / p^z$.
Put also $\alpha := n / p^w$.
From \ref{thm:powers:ite:2} it follows that $\nu_p(i) = \lfloor \nu_p(a_i)/k \rfloor = w$ for every $i \in I$.
Consequently, the $\alpha_i$'s ($i \in I$) together with $\alpha$ are pairwise distinct integers.
From the induction hypothesis and \ref{thm:powers:ite:3}--\ref{thm:powers:ite:4} it follows that
\begin{equation*}
    \nu_p(\alpha_i - \alpha_j) = \nu_p(\beta_i - \beta_j)
\end{equation*}
for all distinct $i, j \in I$. 
Suppose that $I$ is nonempty.
By Lemma~\ref{lem:extension} there exist integers $r$ and $v \geq 0$ such that
\begin{equation*}
    \nu_p(\alpha - \alpha_j) = \nu_p(\beta - \beta_j)
\end{equation*}
for all integers $\beta$ and $j$ such that $\beta \equiv r \pmod {p^{v+1}}$ and $j \in I$. (It can be assumed that $r$ is relatively prime to $p$.
Indeed, if $p$ divides $r$, then $\nu_p(\alpha-\alpha_j)=0$ for every $j\in I$.
Consequently, the $\alpha_j$'s occupy at most $p-2$ residue classes modulo $p$, and hence so do the $\beta_j$'s.
Thus $r$ ca be replaced by an integer relatively prime to $p$ and incongruent to every $\beta_j$ modulo $p$, and take $v=0$.)
If $I$ is empty, just take $v = 0$ and an arbitrary integer $r$ relatively prime with $p$.
Therefore, if
\begin{equation}\label{thm:powers:equ:3}
    b_n \equiv (n^k P_n^{k - 1} / p^z)^{-1} r \pmod {p^{v + 1}} ,
\end{equation}
then
\begin{equation*}
    \nu_p(a_n - a_j) = \nu_p(a_n) + \nu_p(n - j) - \nu_p(n)
\end{equation*}
for all $j \in I$, which is the last equation of \ref{thm:powers:ite:3}.
The other two equations of \ref{thm:powers:ite:3} follow easily from \ref{thm:powers:ite:2} (for $n$ and $j$) and the fact that $\nu_p(a_j) = z$.
In conclusion, combining the conditions \eqref{thm:powers:equ:3} for all prime numbers $p$ such that $p < d_n$, it follows that \ref{thm:powers:ite:3} holds for $i = n$ if
\begin{equation}\label{thm:powers:equ:4}
    b_n \equiv R \pmod M ,
\end{equation}
where $R$ and $M$ are relatively prime positive integers such that $P_n$ divides $M$ and every prime divisor of $M$ is smaller than $d_n$.
(Note that $R$ and $M$ are relatively prime since the right-hand side of \eqref{thm:powers:equ:3} has $p$-adic valuation equal to $0$.)
In particular, the congruence \eqref{thm:powers:equ:2bis} is automatically satisfied.

Finally, the condition \ref{thm:powers:ite:4} is equivalent to
\begin{equation}\label{thm:powers:equ:5}
    n^k P_n^{k-1} b_n - a_j \not\equiv 0 \pmod {p^2}
\end{equation}
for all prime numbers $p \geq d_n$ and all integers $j$ such that $1 \leq j < n$.

It remains to carry out the sieving argument.
Let $X$ be a sufficiently large real number.
In particular, assume that $X > a_{n - 1} / \big(n^k P_n^{k-1})$, so that if $b_n \geq X$ then the left-hand side of \eqref{thm:powers:equ:5} is a nonzero integer.
Among the candidates $b_n \in [X, 2X]$ that satisfy \eqref{thm:powers:equ:4}, the conditions \eqref{thm:powers:equ:2tris} and \eqref{thm:powers:equ:5} exclude at most $n$ residue classes modulo $p^2$ for each prime number $p \geq d_n$. 
Each of these residue classes contains at most $X/(Mp^2)+1$ candidates, since $p\nmid M$.
Moreover, only primes $p$ such that $p^2 \leq 2n^kP_n^{k-1}X$ can exclude any candidate.
Thus the number of excluded candidates is at most
\begin{equation*}
    \frac{nX}{M}\sum_{p \,\geq\, d_n}\frac1{p^2} + O(\sqrt X).
\end{equation*}
Since the total number of candidates is $X/M+O(1)$, the limit superior of the proportion of excluded candidates, as $X \to +\infty$, is at most
\begin{equation*}
    n \sum_{p \,\geq\, d_n} \frac1{p^2}
        < n \sum_{m \,= \, d_n}^\infty \frac1{m(m - 1)}
        = \frac{n}{d_n - 1}
        \leq \frac{n}{(n + 1)^2 - 1}
        = \frac1{n + 2}
        < 1 .
\end{equation*}
Therefore, infinitely many candidates survive and it is possible to pick a sufficiently large $b_n$ so that \ref{thm:powers:ite:5} holds.
This completes the construction of $\bm{b}$ and the proof of Theorem~\ref{thm:powers}.

\section{Proof of Theorem~\ref{thm:primorials}}\label{sec:primorials}

Fix an integer $N \geq 1$.
Let $L$ be the least common multiple of $1, 2, \dots, \pi_N$.
For every integer $n \geq 1$, define
\begin{equation}\label{thm:primorials:equ:1}
    b_n := \frac{L}{p_n^{\nu_{p_n}(L)}}
\end{equation}
and
\begin{equation}\label{thm:primorials:equ:2}
    a_n := \sum_{k = 1}^n b_k .
\end{equation}
Furthermore, put $a_0 := 0$.
Note that $\bm{a} = (a_n)_{n \geq 0}$ is strictly increasing.
Hence, the discriminator $\bm{d} = (d_n)_{n \geq 0}$ of $\bm{a}$ exists.

In order to prove \ref{thm:primorials:ite:1}, it suffices to show that $d_n = \pi_n$ for every positive integer $n \leq N$.
If $i$ and $j$ are integers such that $0 \leq i < j \leq n$, then, by \eqref{thm:primorials:equ:1}, the prime $p_{i+1}$ divides every $b_k$ except $b_{i+1}$.
Hence, by \eqref{thm:primorials:equ:2}, the prime $p_{i+1}$ does not divide the difference
\begin{equation}\label{thm:primorials:equ:3}
    a_j - a_i = \sum_{k = i + 1}^j b_k .
\end{equation}
Consequently, since $p_{i+1}$ divides $\pi_n$, the integers $a_0, \dots, a_n$ are pairwise distinct modulo $\pi_n$.
Thus $d_n \leq \pi_n$.

Let $m$ be a positive integer such that $m < \pi_n$.
On the one hand, there exists a positive integer $k \leq n$ such that $p_k$ does not divide $m$.
On the other hand, the integer $m$ divides $L$.
It follows that $m$ divides $b_k$, which by \eqref{thm:primorials:equ:3} is equal to $a_k - a_{k - 1}$.
Thus $d_n = \pi_n$.
This proves~\ref{thm:primorials:ite:1}.

Now it is time to prove~\ref{thm:primorials:ite:2}.
For the sake of contradiction, suppose that $\bm{a} = (a_n)_{n \geq 0}$ is a sequence of pairwise distinct integers whose discriminator is equal to $\bm{\pi}$.
Fix an integer $n \geq 2$.
Construct a graph $G$ as follows.
The vertices of $G$ are the integers $0, 1, \dots, n$.
Since $\bm{\pi}$ is the discriminator of $\bm{a}$, for every $k \in \{1, \dots, n\}$ there exists at least one pair of distinct vertices $i$ and $j$ such that $a_i - a_j$ is divisible by $\pi_n / p_k$ but not by $p_k$.
Join one of these pairs by an edge labeled $k$.

Note that the $n$ edges of $G$ are distinct.
Furthermore, the graph $G$ is acyclic.
Indeed, if, say, the edge labeled $k$ was on a cycle, all other edge differences would be divisible by $p_k$, which would force the same for the edge labeled $k$, which is a contradiction.

Since $G$ is an acyclic graph with $n + 1$ vertices and $n$ edges, it follows that $G$ must be connected.
Hence $G$ is a tree.
Now delete the edge labeled $n$. 
Every remaining edge joins integers congruent modulo $p_n$. 
Therefore, each of the two components is constant modulo $p_n$.
In other words, among $a_0,a_1,\ldots,a_n$ there are at most two residue classes modulo $p_n$.
But for sufficiently large $n$, the prime $p_n$ exceeds the three pairwise differences between $a_0,a_1,a_2$, which is a contradiction.
This completes the proof of~\ref{thm:primorials:ite:2}.

\bibliographystyle{amsplain-custom}
\bibliography{bibliography}

\end{document}